\documentclass[11pt,a4paper,twoside]{article}
\usepackage{amsthm,amsfonts,amsmath,amscd,amssymb}
\usepackage{latexsym}
\usepackage{euscript}
\usepackage{enumitem}
\usepackage{graphicx}
\usepackage{tikz}
\usepackage{caption}
\usepackage{subcaption}
\usepackage{cite}
\usepackage[utf8]{inputenc}
\usepackage[english]{babel}
\usepackage{xcolor}
\usepackage[hyperpageref]{backref}

\usepackage{jmpag} 

\newcommand{\e}{\varepsilon}

\newcommand{\F}{\mathcal F} 
 
\newcommand{\g}{\text {g}} 
 
\newcommand{\N}{\mathbb N}
\newcommand{\M}{{\cal M}}
\newcommand{\R}{\mathbb R} 
\newcommand{\Z}{\mathbb Z} 

\begin{document}


\title[Dual Thurston Norm of   Euler Class of Bounded Mean Curvature Foliations]{Dual Thurston Norm of   Euler Class of Bounded Mean Curvature Foliations   on  3-Manifolds of Bounded Geometry}



\author{Dmitry V. Bolotov}

\address{B. Verkin Institute for Low Temperature Physics and Engineering of the
	National Academy of Sciences of Ukraine, 47 Nauky Ave., Kharkiv, 61103, Ukraine}
\email{bolotovo@ilt.kharkov.ua}
\orcid{0000-0002-8542-9695}




\BeginPaper 



\newcommand{\ep}{\varepsilon}
\newcommand{\eps}[1]{{#1}_{\varepsilon}}



\begin{abstract}
For closed, irreducible, atoroidal three-dimensional Riemannian manifolds of bounded geometry, we obtain an upper bound for the dual Thurston norm of the Euler class of the distribution tangent to a smooth codimension one foliation whose leaves have uniformly bounded mean curvature. 
\end{abstract}
	\key{3-manifold, foliation, Euler class,  mean curvature.}
	
	\section{Introduction}\label{Int}
	
We  say that a closed Riemannian $n$-manifold  $(M,g)$  is of   {\it  bounded geometry} (with constants $K_0, i_0, D$) if the sectional curvature $K$ of the manifold $M$, the  injectivity radius $\mathrm{inj}(M)$, and the diameter $\mathrm{Diam}(M)$ satisfy the following conditions:
	\begin{itemize}
		\item [1.]  $|K|\leq K_0$,
		\item [2.] $ \mathrm{inj}(M) \geq i_0 $,
		\item [3.] $\mathrm{Diam}(M)\leq D$,
	\end{itemize}

				\begin{remark} \label {REM}
					Let us recall   Croke's inequality \cite{Croke}:
					
					$$
					\mathrm{Diam} (M)\leq  \frac{2n^n \alpha(n)^{n-1} \mathrm{Vol}(M)}{ \mathrm{inj}(M)^{n-1} \alpha(n-1)^n}, 
					$$  
					
					where $\alpha(n)$  is the volume of the unit $n$-dimensional Euclidean sphere. 
					
					 Thus, bounds on the volume and injectivity radius imply a bound on the diameter, hence, the restriction on the diameter can be replaced with a restriction on the volume:
					\begin{itemize}
						
						\item [$3'$.]$\mathrm{Vol}(M)\leq V_0$.

					\end{itemize}
					
						The converse is also true.  As follows from     the volume comparison theorem (see \cite{Pet}):  
						$$ \mathrm{Vol}(M)\leq V_{-K_0}(D),$$
						where $V_{-K_0}(D)$ is the volume of a sphere of radius $D$ in a space of constant negative curvature $-K_0$,  and   thus the boundedness  of the volume follows from the boundedness of the diameter and the sectional curvature. In particular, we can take $V_0:= V_{-K_0}(D)$.
	\end{remark}
	
	Let us   denote the class of  bounded geometry  $n$-manifolds by $\M(n, K_0,i_0, D)$. 

\

The Cheeger--Gromov compactness theorem can be reformulated as follows (suggested by D. Brittain):

\begin{theorem}[\cite{Peters},Theorem 4.4.]\label {Peters}
	Let ${(M_k, g_k)}$ be a sequence of $n$-manifolds in $\M(n, K_0,i_0, D)$,
	then there exists a subsequence  $(M_l, g_l)$  with the following properties:
	\begin{enumerate}
		\item [(i)] Each $M_l$ is diffeomorphic to a single fixed manifold $M$.
		\item [(ii)] There exist diffeomorphisms $F_l : M \to M_l$ such that ${(F_l)^ *g_l}$  converges
		in  $C^1$ to a $C^{1+\alpha}$-metric $g$ on $M$, $\alpha \in (0,1)$.
		\item [(iii)] \  $\mathrm{Diam} ( M_l )$ converges to $\mathrm{Diam} (M)$.
		\item [(iv)] \  For the injectivity radii we have  $\overline{\lim_{l\to \infty}}\ { \mathrm{inj}(M_l)}\leq  \mathrm{inj}(M)$.
		\item [(v)] If $ \mathrm{exp}^l$  denotes the exponential map of $M_l$, $ \mathrm{exp}$ that of $(M, g)$, then
		$((F_l)^*  \mathrm{exp}^l )_p$  converges to $ \mathrm{exp}_p$ uniformly on compact
		subsets of $T_pM$, and $ \mathrm{exp}_p$ is Lipschitz.
	\end{enumerate}
\end{theorem}

Let us note an important corollary  of this theorem. 

\begin{corollary}\label {ft}
	The number of diffeomorphism classes of Riemannian manifolds in $ \M(n, K_0,i_0, D)$ is  finite.
\end{corollary}

	 Let $\F$ be a transversely oriented $C^\infty$ codimension-one foliation on a closed, oriented, three-dimensional Riemannian manifold $ M^3$.  We say that the  foliation $\F$ is of {\it bounded mean curvature}  (with a constant $H_0$)  if  the mean curvature $H $  of the leaves  satisfies the condition 
	 $$ |H| \leq H_0$$     
	for	some fixed  constant $H_0$.   We will denote the class of such foliations as $F_{H_0}$.

	Recall that a 3-manifold $M^3$ is called {\it irreducible} if each  embedded sphere bounds  a ball in $M^3$,  and $M^3$ is called {\it atoroidal} if it contains no incompressible tori. 
	
	\begin{remark}
		A closed 3-manifold $M^3$ of negative sectional curvature is an example of an irreducible  atoroidal  3-manifold. The atoroidality follows from the  fact that  the fundamental group $\pi_1(M^3)$  is  hyperbolic in the sense of Gromov  and, therefore, does not contain a free abelian subgroup of rank $2$ (see \cite{Gr}).  
	\end{remark}

	 Recently,    we obtained  an upper bound on the $L^2$-norm of the real Euler class $e(T\F)$ of  the distribution $T\F$ tangent to  arbitrary transversely oriented codimension one foliation $\F$, defined on a  closed irreducible orientable Riemannian 3-manifold $M^3$, in terms of constants controlling the geometry of a foliated manifold.  In the present setting, this result can be reformulated as follows:
	
	\begin{theorem}[\cite{B2}]\label{main}
	Let $M^3$ be a closed oriented  irreducible Riemannian 3-manifold  from the class $\M(3, K_0,i_0, D)$  and $\F\in F_{H_0}$ be a transversely   oriented foliation of bounded mean curvature  on $M^3$. Then there exists a constant $C_1 (K_0,i_0, D,H_0)$ such that 
	$$ ||e(T\F)||^*_{L^2} \leq C_1.$$
		\end{theorem}

	In this paper, we prove an analogous result for the dual Thurston  norm of the Euler class of the distribution $T\F$. The following theorem holds.

			\begin{theorem}[Main theorem]\label{Main}
	Let $M^3$ be a closed oriented  irreducible atoroidal  Riemannian 3-manifold  from the class $\M(3, K_0,i_0, D)$  and $\F\in F_{H_0}$ be a transversely   oriented foliation of bounded mean curvature  on $M^3$. Then there exists a constant $C_2 (K_0,i_0,D,H_0)$ such that 
	$$ ||e(T\F)||^*_{Th} \leq C_2.$$
		\end{theorem} 
		
		\begin{corollary}
		For a closed oriented irreducible and atoroidal 3-manifold $M^3$, at most finitely many cohomology classes in $H^2(M^3;\Z)$ can be realized as Euler classes of the tangent distribution $T\F$ to the transversely oriented  foliation $\F$ on $M^3$, provided that there exists a Riemannian metric $g$ on $M^3$ with the properties $(M^3,g)\in \M(3, K_0,i_0, D)$ and $\F \in F_{H_0}$.
			\end{corollary}
		
		\begin{remark}
			Theorem \ref{Main} generalizes the corresponding result for the minimal foliation ($H_0\equiv 0$).  Recall that a minimal foliation $\F$ is taut \cite {Sul},  and for such   foliations  we have   \cite{Th}: 
			$$ ||e(T\F)||^*_{Th} \leq 1.$$  
			\end{remark}
	
	\begin{remark}
		Note that the $L^2$ -  norm depends on the Riemannian metric, unlike the Thurston norm, which is a topological invariant of the manifold.  
		\end{remark}
		\section  {Background material}
		
		\subsection{Mappings to the circle.}\label{harm}
	
	Let $(M,g)$ be a closed oriented Riemannian $n$-manifold. 
	Recall that 
	\begin{equation}\label{S^1}
		H^1(M;\Z)\cong [M,S^1] \ \text{(homotopy classes of mappings to the circle)}
	\end{equation} 
	and each cohomology class 
	\begin{equation}\label{a}
		a\in H^1(M;\Z)
	\end{equation} 
	can be obtained as an  image of the generator $[S^1]^*\in H^1(S^1;\Z)\cong \Z$ under the homomorphism $f^*:H^1 (S^1;\Z)\to H^1(M;\Z)$ induced by  the  mapping $f: M\to S^1$  uniquely  defined up to homotopy. Recall that the group $H_{n-1}(M;\Z)\overset{PD}\cong H^1(M;\Z)$ is torsion-free and we can identify $H^1(M;\Z)$ with  the integer lattice $H^1(M;\Z)_{\R}\subset H^1(M;\R)$ and $H_{n-1}(M;\Z)$ with   the integer lattice $H_{n-1}(M;\Z)_{\R}\subset H_{n-1}(M;\R)$ respectively. Observe that  the Poincar\'e duality $H^1(M;\R)\overset{PD}\cong  H_{n-1}(M;\R)$ induces the Poincar\'e duality  of integer lattices  $H^1(M;\Z)_{\R}\overset{PD}\cong  H_{n-1}(M;\Z)_{\R}. $
	
	We identify $S^1 $ with the unit-length circle $\R/\Z$ with the natural parameter $\theta$. If $f$ is  a smooth map, then the preimage $f^{-1}(\theta)$ of a regular value $\theta\in S^1$ is a smooth (not necessarily connected)  oriented    submanifold $M^{n-1}\subset M$  representing the class $[M^{n-1}]\in H_{n-1}(M;\Z)_{\R}$ dual to    the cohomology class   $a$ (see \eqref{a}).

	We will   use the isomorphism between  singular cohomology with real coefficients and de Rham cohomology.
	Recall that each homotopy  class in $ [M,S^1]$ can be represented by a harmonic map \cite{ES}. 	Let $$u:M\to S^1$$ be  a harmonic map representing  the nontrivial  class $$[u] \in [M,S^1]\cong H^1(M;\Z).$$  Observe that $$\alpha = u^* d\theta, \ \theta \in S^1$$ is a harmonic 1-form  $(d\alpha=\delta\alpha=0 )$ on $M$ corresponding to the  integer lattice class $[u]\in H^1(M;\Z)_{\R}$. Indeed, locally, the Riemannian Laplacian  $\Delta_g u =d\delta u+\delta du = \delta d u$  of the function $u$ is  zero iff $du =u^* d\theta$ is a harmonic form.  
	
	\subsection {$L^p$ - norms on homology and cohomology.}
	On the space of differential $k$-forms $\Omega^k(M)$,    one can introduce  $L^p$-norm, $p\in [1,\infty)$:  
	\begin{equation}\label{hn} 
		||\alpha||^*_{L^p} = ({\int_{M}|\alpha_x|^p\mathrm{dVol}})^{\frac{1}{p}},\end{equation}
	where   $$|\alpha_x| = \sqrt{*(\alpha_x \wedge *\alpha_x)},  \ x\in M,$$
	and $*$ denotes the Hodge star operator.
	  
	\begin{remark} In three-dimensional vector space $T_xM^3$ each  $k$-form  $\alpha_x$  is simple and   $|\alpha_x|$ coincides with the comass norm: 
	$$  ||\alpha_x|| = \max \alpha_x(e_1,\dots,e_k),$$
	where the maximum  is taken over all orthonormal  frames  $(e_1,\dots,e_k)$ in $T_xM^3$. 
	\end{remark}
	
	  $L^{\infty}$-norm on $\Omega^*(M)$  is defined as follows:
	$$||\alpha||^*_{L^{\infty}}:=\max_{x\in M} |\alpha_x|.$$
	
	The norm \ref{hn} induces the $L^p$-norm , $p\in [1,\infty]$, on the de Rham cohomology of $M$ as follows. Let $a\in H^k(M;\R)$, then we set 
	
	$$ ||a||^*_{L^p}:= \inf_{\alpha} \{||\alpha||^*_{L^p}: \alpha \in \Omega^k(M) \  \text{is a smooth closed $k$-form representing }  a\}. $$
	
	 Let   $\mathcal H^k(M)$  denote the subspace of harmonic $k$-forms in $\Omega^k(M)$. From de Rham-Hodge theory it follows  $||a||^*_{L^2} = ||\alpha||^*_{L^2} $, where $\alpha \in \mathcal H^k(M) $ is the unique harmonic form   representing the class  $a\in H^k(M;\R)$.

	The non-degenerate Kronecker pairing
	$$
	\langle,\rangle:H^k(M;\R) \times H_k(M;\R) \to \R
	$$
	induced by integration of closed forms over cycles, allows us to define  the $L^p$-norm \newline $||\cdot||_{L^p}$  on $H_k(M;\R)\cong H^k(M;\R)$  dual to the $L^p$-norm  $|| \cdot||^*_{L^p}$ on $H^k(M;\R)$. 
	As was shown in \cite {BK}  
	\begin{equation}\label{PD}
	PD: (H^i(M ;\R), || \cdot||^*_{L^p}) \to (H_{n-i}(M; \R), || \cdot||_{L^q}) 
	\end{equation}
	is an isometry for $i=1, n-1$, where $\frac{1}{p}+\frac{1}{q}=1.$

	\subsection{Stable norm.}

	 The norm $|| \cdot || _{L^{\infty}}$    coincides with  the {\it stable norm}  $||\cdot ||_{st}$ on the vector space  $H_k(M;\R)$, which can be defined as follows (see \cite{Gr}, \cite{Fed}):
		
		\begin{definition}
			The stable norm $||h||_{st}$ of $h \in  H_k (M; \R)$ is the infimum of the volumes $\mathrm{vol}_k(g)(c ) = \sum_i |r_i| \mathrm{vol}_k(g) (\sigma_i)$  over all real Lipschitz
			cycles $c = \sum_ir_i\sigma_i, \ r_i\in \R,$ representing $h$. 	Here the volume $\mathrm{vol}_k(g)(\sigma)$ of a Lipschitz $k$-simplex $\sigma : \Delta_k\to  M$ is the
			integral over the $k$-simplex $\Delta_k$ of the “volume form” of the pullback Riemannian metric $\sigma^*(g)$.
			\end{definition} 
	
	As was shown in \cite{Fed},  $||\cdot ||_{st}$  is indeed a norm. 
The geometric meaning  of  the stable norm of integer classes is as  follows \cite{Fed}.
Given an integer class $h \in H_k(M;\Z)$ , let $\mathrm{vol} _k(g)(h)$ denote the infimum of the Riemannian volumes $\mathrm{vol}_k(g)(c ) = \sum_i |n_i| \mathrm{vol}_k (g) (\sigma_i)$ of all integer $k$-cycles  $c = \sum_in_i\sigma_i, \ n_i \in \N, $ representing $h$.

Let $h_{\mathbb R}\in H_k(M,\mathbb \Z)_{\R}$ denote the class 	corresponding to $h$, then 

$$ ||h_{\mathbb R}||_{st} =\lim_{i\to\infty}\frac{1}{i} \mathrm{vol}_k(g)(ih).$$

The following deep result, which   we will use later,  is due to  W. Banaszczyk.

\begin{theorem}[\cite{Ban}]\label{Ban}
	Consider a $b$-dimensional normed real vector space $(V, ||\cdot||)$ and a lattice $L\subset V$,in particular, $\mathrm{rk} (L)=b$.
	For $1\leq i\leq b$  we let $\lambda_i (L, ||\cdot||)$ denote the minimal $\lambda$ for which there exist $i$ linearly independent vectors in $L$  of norm smaller than or equal to $\lambda$. 
Let $L^*$ denote the lattice dual to $L$ in the dual space $V^*$  and let\ \ \  $||\cdot ||^*$ denote the norm dual to $||\cdot||$.  	There exists a constant $A$ (independent of the lattice $L$!) such that: 
	$$ \lambda_i(L, ||\cdot ||) \lambda_{b-i+1} (L^*,||\cdot ||^*) \leq A b(1 + \log b).    $$
\end{theorem}

\begin{definition}
	For a closed  Riemannian manifold $(M,g)$ the value  $$\mathrm{stsys}_k (M,g) := \lambda_1(H_k(M,\Z)_{\R}, ||\cdot||_{st})$$  is called the stable systole of $(M,g)$.  
\end{definition}

	\subsection{Thurston norm.}

	The Thurston norm of $a\in H_2(M^3;\mathbb Z)$ on a closed oriented 3-manifold $M^3$ is defined as follows: 
	$$
	|| a ||_{Th} = \inf \{\chi_{-}(\Sigma) | \Sigma \text {\ is  embedded  surface representing}   
	\	a \},
	$$
	where $\chi_{-} (\Sigma) = \max\{ -\chi(\Sigma), 0\}$. Recall that $\chi(\Sigma)=2-2\g$  denotes the Euler characteristic of a surface $\Sigma$ of genus $\g$.  When $\Sigma$ is not connected, define $\chi_- (\Sigma) $ to be the sum $\chi_- (\Sigma_1 ) + \dots +\chi_- (\Sigma_k)$, where $\Sigma_i, \ i=1,\dots, k$ are the connected components of $\Sigma$.
	As Thurston showed, the Thurston norm can be extended in a unique way to a seminorm on $H_2(M^3,\mathbb R)$. 	
	
	If we assume that $M^3$ is an irreducible atoroidal oriented Riemannian 3-manifold, for example, $M^3$ is a closed oriented 3-manifold admitting a Riemannian metric with negative sectional curvature, then $|| \cdot ||_{Th} $ becomes a norm  in $H_2(M^3,\mathbb R)$.  In this case we can define the dual Thurston norm as follows:
	\begin{equation}
		||\alpha||^*_{Th} = \sup_{\Sigma} \frac{\langle \alpha, [\Sigma]\rangle }{||[\Sigma]||_{Th}}, 
	\end{equation}
	where  $\alpha \in H^2(M^3,\mathbb R)$ and the supremum being taken over all compact oriented surfaces $\Sigma$ embedded in $M^3$ such that $0\not=[\Sigma]\in H_2(M^3;\Z)$.  
	
	Thurston proved that the convex hull of the Euler classes of taut  foliations (i.e., foliations with minimal leaves for some Riemannian metric on $M^3$) is the unit ball for the dual Thurston norm.  In particular,  as was noted above,
			$||e(T\F)||^*_{Th}\leq 1$ for the taut foliation $\F$.

	Define the Thurston norm on $H^1(M^3;\R)$ by setting 
	$$||a||_{Th} := ||PD(a)||_{Th}, \   a\in H^1(M^3;\R).$$

	D. Stern estimated an average Euler characteristic of a surface dual to the harmonic mapping of $M^3$  into the  unit-length   circle, which made it possible to estimate Thurston's norm from above: 
	
	\begin{theorem}[\cite{St}]
				Let  $M^3$ be a  closed oriented irreducible  3-manifold and 	 \newline $u:M^3\to S^1$ be  a harmonic map to the  unit-length   circle, representing  the nontrivial  class $[u] \in [M^3,S^1]\cong H^1(M^3 ;\Z)$.  Then we have: 
	\begin{equation} \label{St1} 
		||\alpha||_{Th}\leq \int_{\theta\in S^1}-\chi(\Sigma_{\theta}) \leq \frac{1}{4\pi}||\alpha||^*_{L^2}||R^-||_{L^2},
	\end{equation}
	where $R^-:=\min\{0,R\}$ is the negative part of the scalar curvature $R$ and $\alpha = u^*d\theta$.
	\end{theorem}

		\section {Proof of the Main theorem} 
	
The proof of  Main theorem is based on the following three lemmas.

	\begin{lemma}\label{L1}
		$$ s_k:=\inf_{(M,g)\in \M(n, K_0,i_0, D)} \mathrm{stsys}_k(M,g)>0$$ 
		\end{lemma}
		\begin{proof}
	Suppose, by contradiction, that this is not the case, and there exists a sequence  $(M_i,g_i) \subset \M(n, K_0,i_0, D)$   such that $\mathrm{stsys}_k(M_i,g_i) \to 0$.  Then by Theorem \ref{Peters} there exists a subsequence $(M_l, g_l)$  and $ (M,g)$ with properties $(i) - (v)$. We   identify      $M_l,$ with $M$   and   ${(F_l)^ *g_l}$  with  $g_l$  respectively, via the diffeomorphism $F_l: M \to M_l$.  
Since $g_l \to g$, for arbitrary $\varepsilon$ and large enough    $l$ we have:
	$$ (1-\e) g_l \leq g \leq (1+ \varepsilon ) g_l,$$
	that implies that for any $p\in M$ and  any $k$    vectors   $\{v_1,\dots,v_k\} \in  T_pM$  we have:
	$$(1-\e)^{k/2} \sqrt{\det (g_l(v_{i},v_{j}))} \leq \sqrt{\det  (g(v_{i},v_{j}))}\leq (1+\e)^{k/2}\sqrt{\det (g_l(v_{i},v_{j}))},$$
	 $i, j \in \{1,\dots,k\}$.
	 
		It means that for any   Lipschitz cycle $c$,  representing an arbitrary nonzero class $h \in H_k(M,\Z)_{\R}$, we have: 
	$$ (1-\e)^{k/2}\mathrm{vol}_k (g_l)(c ) \leq \mathrm{vol} _k(g)(c )\leq (1+\e)^{k/2}\mathrm{vol}_k(g_l)(c ).$$
	This implies:
	
	$$ (1-\e)^{k/2}\mathrm{vol}_k (g_l)(h ) \leq \mathrm{vol} _k(g)(h )\leq (1+\e)^{k/2}\mathrm{vol}_k(g_l)(h).$$

By assumption, one can find a sequence of nonzero homology classes $h_l \in H_k(M;\Z)_{\R}$ such that $\mathrm{vol}_k(g_l)(h_l) \to 0$ as $l\to \infty$. 
	
Since $\e$ is  arbitrarily, we conclude that: 
	
	$$0=\lim _{l\to \infty} \mathrm{stsys}_k(M,g_l) = \mathrm{stsys} _k(M,g).$$
	But  $ \mathrm{stsys} _k(M,g)>0$ because $||\cdot||_{st}$ is a norm. This contradiction  completes  the proof.  
	\end{proof}

		Let $M^3\in \M(3, K_0,i_0, D)$  be a closed oriented  irreducible atoroidal  Riemannian 3-manifold  and $b = \dim H^1(M^3;\R)$.  Then by Lemma \ref{L1} and  Banaszczyk's theorem  \ref{Ban} there exists  an integer basis ${\bf e} =\{e_i, \ i=1,\dots, b\} \subset H^1(M^3;\mathbb Z)_{\mathbb R}$ of  $ H^1(M^3;\mathbb R)$  which  satisfies: 
		$$  ||e_i||^*_{L^{\infty}}\leq\frac{Ab(1+\log b)}{s_1}  $$
		
	Since, in addition, the following inequality holds  for each $1$-form  $\alpha$ :
	
	$$(\int_{M^3}|\alpha_x|^2\mathrm{dVol})^{\frac{1}{2}} \leq ||\alpha||^*_{L^{\infty}} \mathrm{Vol}(M^3)^{\frac{1}{2}} ,$$
		  we obtain:
		
		$$||e_i||^*_{L^2}\leq V^{\frac{1}{2}}_0 ||e_i||^*_{L^{\infty}}\leq V^{\frac{1}{2}}_0\frac{Ab(1+\log b)}{s_1},   $$ 
		where $V_0:= V_{-K_0}(D)$ (see Remark \ref {REM}).  
		
		By Stern's inequality    \ref{St1}  the following holds : 
		
		\begin{equation}\label{33}
			||e_i||_{Th}\leq  \frac{6}{4\pi}V_0\frac{Ab(1+\log b)}{s_1}K_0.
		\end{equation}
		
	Clearly,  
		
			\begin{equation}\label{beta1}
								 \beta_1:= V^{\frac{1}{2}}_0\frac{Ab^2(1+\log b)}{s_1}  \geq \sum^b_{i=1}||e_i||^*_{L^2} 
				 \end{equation}
		and 
		\begin{equation}\label{beta2} 
						\beta_2:= \frac{6}{4\pi}V_0\frac{Ab^2(1+\log b)}{s_1}K_0 \geq \sum^b_{i=1}||e_i||_{Th} .
						\end{equation}			
						
		    The $\max$ - norm on $H^1(M^3;\mathbb R)$ is defined as follows:
		
		$$|| \sum^b_{i=1}\xi_i e_i||_{\max} = \max_i{|\xi_i|}. $$

		\begin{lemma}
			The norm  $||\cdot||_{Th}$  is  continuous on $(H^1(M^3;\mathbb R), || \cdot||_{\max})$.
			\end{lemma}
	 
\begin{proof}
	For any   vectors $\xi(\xi_1,\dots,\xi_b)\in H^1(M^3;\mathbb R),$ and $ \nu(\nu_1,\dots,\nu_b)\in H^1(M^3;\mathbb R)$ we have:   
	$$ |\ ||\sum^b_{i=1}\xi_ie_i||_{Th}- ||\sum^b_{i=1} \nu_ie_i||_{Th}\  |\leq  ||\sum^b_{i=1} (\xi_i-\nu_i)e_i||_{Th} \overset{\eqref{beta2}}\leq \beta_2 || (\xi-\nu)||_{\max}.$$
	
	\end{proof}
	
		Let $B $ be   the  unit ball  of $||\cdot||_{\max}$ with the boundary  $$S:= \partial B.$$

Let  $E:=	\{\bf{e}\}$  denote the set  
  of  an integer bases  of    $H^1(M^3; \R)$,   satisfying \eqref{33}. The set $E$ is finite because $||\cdot||_{Th}$ is a norm, and every ball with respect to this norm is compact.  
	 
	Let us define  
	$$ \gamma:=\min_{{\bf e}\in E} \min_{x\in S(\bf e)}  ||x||_{Th}.$$
Since $H^1(M^3;\R)$ is a vector space of finite dimension, and $||\cdot||_{\max}$ is a norm,  $S$ is compact.  Therefore,  there exists $x_0 \in S$ such that $||x_0||_{Th}=\min_{x\in S(\bf e)} ||x||_{Th}$. Since $x_0\not=0$ and $||\cdot||_{Th}$ is a norm, we conclude that $$\gamma >0.$$

	\begin{lemma}
		
		\begin{equation} \label{beta}||\cdot||^*_{L^2} \leq \frac{\beta_1}{\gamma }||\cdot||_{Th} \ \ \ \text {on $H^1(M^3;\mathbb R).$}
		\end{equation}
	\end{lemma}	
	\begin{proof}
		Note,  that $\forall \xi \not=0, \xi\in H^1(M^3;\mathbb R)$, we have :  
		$$||\xi||^*_{L^2}\leq \beta_1 || \xi ||_{\max}. $$
		
		On the other hand we have :
		
		$$|| \xi||_{Th} = || \xi|| _{\max} \Big |\Big |\frac{\xi}{|| \xi|| _{\max}}\Big | \Big |_{Th} \geq \gamma  || \xi|| _{\max}.$$
		
	By comparing these two inequalities, we obtain the result. 
		\end{proof}

	From Theorem \ref{main}, \eqref{PD} and \eqref{beta} $\forall h\not=0, h\in H^1(M^3;\R)$ follows:

	$$
	|e(T\F)(PD(h))| \leq C_1(K_0,i_0,D,H_0)||h||^*_{L^2}\leq C_1\frac{\beta_1}{\gamma}||h||_{Th}   
	$$
	Thus $$ 	||e(T\F)||^*_{Th}\leq C:=C_1\frac{\beta_1}{\gamma}. $$

		Note that $C$ depends on the  topological  type  of $M^3$, but it follows from Remark \ref{ft}, that the  set  of such types  is finite.  We set $$C_2:= \max_{M^3\in\M(3, K_0,i_0, D)} C(M^3),$$     
		which completes the proof of Main theorem.  
		
	\subsection{Tool Use}

We  used AI to check grammar.


\EndPaper


\end{document}